\documentclass[reqno]{amsart}
\usepackage[margin=1in]{geometry}
\usepackage{amsmath, amssymb, amsthm,bbm,bm}
\usepackage[shortlabels]{enumitem}
\usepackage{url}
\usepackage[hidelinks]{hyperref}
\usepackage[capitalize]{cleveref}

\theoremstyle{plain}
\newtheorem{thm}{Theorem}
\newtheorem{lemma}[thm]{Lemma}
 
\newtheorem{prop}[thm]{Proposition}

\newtheorem{conj}[thm]{Conjecture}

\theoremstyle{definition}
\newtheorem{defn}[thm]{Definition}

\newtheorem{example}[thm]{Example}

\theoremstyle{remark}
\newtheorem*{rem}{Remark}

\numberwithin{thm}{section}
\crefname{thm}{Theorem}{Theorems}
\Crefname{thm}{Theorem}{Theorems}
\crefname{prop}{Proposition}{Propositions}
\Crefname{prop}{Proposition}{Propositions}
\crefname{conj}{Conjecture}{Conjectures}
\Crefname{conj}{Conjecture}{Conjectures}

\newcommand{\abs}[1]{\left\lvert#1\right\rvert}

\newcommand{\floor}[1]{\left\lfloor #1 \right\rfloor}

\newcommand{\paren}[1]{\left( #1 \right)}
\newcommand{\sqb}[1]{\left[ #1 \right]}
\newcommand{\set}[1]{\left\{ #1 \right\}}

\newcommand{\R}{\mathbb R}
\newcommand{\Q}{\mathbb Q}
\newcommand{\Z}{\mathbb Z}
\newcommand{\RP}{\mathbb{RP}}

\DeclareMathOperator*{\spn}{span}
\DeclareMathOperator{\GL}{GL}
\DeclareMathOperator{\cont}{cont}

\newcommand{\cP}{\mathcal P}
\newcommand{\cQ}{\mathcal Q}
\newcommand{\cR}{\mathcal R}
\newcommand{\cL}{\mathcal L}

\title{Tight examples for the Szemer\'edi--Trotter theorem}
\author{J\'ozsef Solymosi}
\address{Department of Mathematics, University of British Columbia, Vancouver, BC, Canada; and \'Obuda University, Budapest, Hungary}
\email{solymosi@math.ubc.ca}
\author{Jonathan Tidor}
\address{Department of Mathematics, Princeton University, Princeton, NJ 08544, USA}
\email{jtidor@princeton.edu}

\date{}

\begin{document}

\begin{abstract}
We give a simple construction of $n$ points and $n$ lines in the plane with $\Theta(n^{4/3})$ incidences. This configuration is symmetric under point-line duality and, unlike previous constructions, the point set cannot be written as a Cartesian product. We show this in a strong sense: any Cartesian product of size $n$ intersects the point set in at most $n^{5/6+o(1)}$ points, even after applying a projective transformation.

We show that this construction is part of a 2-dimensional family of tight examples for the Szemer\'edi--Trotter theorem. This family interpolates between Erd\H{o}s's construction, Elekes's construction, and this new symmetric construction. We also show that there is an analogous family of tight examples defined over each algebraic number field with a real embedding.

Inspired by these constructions, we state a precise conjecture that describes the structure of configurations of $n$ points and $m$ lines with $\Theta(n^{2/3}m^{2/3})$ incidences. Very recently this structural conjecture was resolved by AI.
\end{abstract}

\maketitle

\section{Introduction}

For a set of points $\cP$ and a set of lines $\cL$, both lying in $\R^2$, write $I(\cP,\cL)$ for the number of \emph{incidences}: pairs $(p,\ell)\in\cP\times\cL$ so that the point $p$ lies on the line $\ell$. The Szemer\'edi--Trotter theorem, a foundational result in incidence geometry, gives an asymptotically tight bound on the number of incidences.

\begin{thm}[{\cite{ST83}}]
\label{thm:szemeredi-trotter}
Let $\cP$ be a set of $n$ points and $\cL$ be a set of $m$ lines, both in $\R^2$. Then
\[I(\cP,\cL)=O(n^{2/3}m^{2/3}+n+m).\]
\end{thm}

The result is most interesting in the regime $m^{1/2}\leq n\leq m^2$ where the first term dominates. In the introduction we will assume $n=m$ for simplicity; in this case the Szemer\'edi--Trotter theorem gives a bound of $O(n^{4/3})$ on the number of incidences.

The result is tight: Erd\H{o}s observed that for a square section of the integer lattice, $\cP=[n^{1/2}]\times[n^{1/2}]$, one can choose a set $\cL$ of $n$ lines so that $I(\cP,\cL)=\Theta(n^{4/3})$ \cite{Erd85}. A different construction was given by Elekes: he showed that for $\cP=[n^{1/3}]\times[n^{2/3}]$, one can also choose a set $\cL$ of $n$ lines so that $I(\cP,\cL)=\Theta(n^{4/3})$ \cite{Ele02}. Though these point sets may seem quite similar, the two constructions are fairly distinct. This can be seen by looking at the line sets. In the Elekes construction, one takes $\cL$ to consist of the lines $\{y=ax+b\}$ with $(a,b)\in[n^{1/3}]\times[n^{2/3}]$. In the Erd\H{o}s construction, one takes $\cL$ to consist of the lines $\{y=(a/c)x+b/c\}$ with $a,c\in[n^{1/6}]$ and $b\in[n^{2/3}]$.

In this note, we present a third, distinct construction which we call the \emph{symmetric construction}. In this construction we take
\[\cP=\set{\paren{\frac xz,\frac yz}: x,y,z\in [n^{1/3}]}\]
and
\[\cL=\set{\set{y=\frac acx+\frac bc}: a,b,c\in [n^{1/3}]}.\]
In the next section we describe this construction more naturally as the radial projection of a 3-dimensional lattice and prove that it has $\Theta(n^{4/3})$ incidences. We call this the symmetric construction because it is symmetric under point-line duality.

One interesting feature of the symmetric construction is that $\cP$ is not the Cartesian product of arithmetic progressions. In fact we will show that, even after applying a projective transformation to the plane, every Cartesian product $S\times T$ of size at most $n$ contains at most $n^{5/6+o(1)}$ points of $\cP$, which is tight. This construction shows that it is too much to hope that tight examples for the Szemer\'edi--Trotter theorem are Cartesian products of two sets. This answers a question of Dasu--Sheffer--Shen in the negative \cite[Problem 2]{DSS25}. Instead, the symmetric construction suggests that tight examples should be the radial projection from $\R^3$ of the Cartesian product of three sets.  

\subsection{A family of tight examples}

Sheffer and Silier showed that there is a one-dimensional family of tight examples interpolating between the Erd\H{o}s and Elekes constructions \cite{SS24}. In \cref{sec:family-of-examples} we will show that there is a two-dimensional family of tight examples interpolating between the Erd\H{o}s, Elekes, and symmetric constructions. The point sets in this family are the radial projection from $\R^3$ of the Cartesian product $[n^\alpha]\times [n^\beta]\times [n^\gamma]$ for appropriate $(\alpha,\beta,\gamma)\in\R_{\geqslant0}^3$ with $\alpha+\beta+\gamma=1$.

The above examples are all defined over $\Q$. Prior work of Guth--Silier generalizes the known constructions from $\Q$ to $\Q(\sqrt{k})$ for a bounded square-free integer $k$ \cite{GS25}. Later works of Currier \cite{Cur25a,Cur25b} further generalize this idea to algebraic number fields. In this paper we will show that the two-dimensional family of examples also admits the same generalization.

\subsection{The structural Szemer\'edi--Trotter problem}

The structural Szemer\'edi--Trotter problem asks for a characterization of configurations of points and lines where the number of incidences is close to the upper bound. Known results either find local structure \cite{Sol06,MS21} or give some mild global information about the configuration \cite{KS23,CSY26}. No known result gives any arithmetic information about tight configurations. In general, giving a structural characterization of tight examples is a hard problem in discrete geometry and has only been done in a few instances. One of these is the Green--Tao theorem on ordinary lines \cite{GT13} and another is a result of Chao and Yu on the joints theorem \cite{CY23}. In both of these cases the sharp answer is known exactly; furthermore, for the joints problem a structural characterization is only known for configurations which exactly match the extremal bound.

In contrast, for the Szemer\'edi--Trotter theorem, it is still open to determine the correct constant (see \cite{BST23}) and there is no conjecture in the literature on the precise structure of extremal examples. A natural conjecture is that the above families of examples are essentially the only ones. More precisely, given a tight example, one can produce another tight example (possibly with a worse constant) with one of the following operations: apply a projective transformation to $\R^2$; apply point-line duality; pass to a subconfiguration containing a constant fraction of the points, lines, and incidences; or add a constant factor more points and lines arbitrarily. In \cref{sec:structure} we give a precise conjecture that the only tight examples for the Szemer\'edi--Trotter theorem can be produced from our family of examples by the above transformations.

Very recently, this structural Szemer\'edi--Trotter conjecture, \cref{conj:structure}, was proved by AI. An entirely AI-generated writeup of the proof is available at \cite{Hex}; this writeup has neither been verified nor edited for readability. We intend to publish a human-readable proof of this result in the future. 

\subsection*{Statement on AI use}

The symmetric construction was discovered by GPT-6 Astra when prompted to find sharp examples for the Szemer\'edi--Trotter theorem without dense Cartesian products. Most of the proofs in this paper follow from standard techniques in discrete geometry; some of the details were filled in with AI assistance. \cref{thm:not-cartesian-product,ex:breaking-56} are technical computations due to GPT-6.3 Astra. All proofs appearing in this paper are entirely human-written. The statement of the structural conjecture, \cref{conj:structure}, is due to the authors. Its proof, which can be found at \cite{Hex}, is due entirely to GPT-6.3 Astra.

\subsection*{Acknowledgements}

The first author is supported by an NSERC Discovery Grant and the ADVANCED 156884 grant of the National Research, Development, and Innovation Office of Hungary. The second author is supported by NSF Award DMS-2554092. He  thanks Hung-Hsun Hans Yu for many helpful conversations on this topic.

\section{The symmetric construction}
\label{sec:symmetric-construction}

While the Szemer\'edi--Trotter theorem is typically stated in $\R^2$, it is equivalent to work in the real projective plane $\RP^2$. Indeed, any configuration of points and lines in $\R^2$ can be embedded in $\RP^2$ via the standard embedding $(x,y)\mapsto [x:y:1]$. Conversely, any finite configuration of points and lines in $\RP^2$ can be viewed as lying in $\R^2$ after taking a generic embedding of $\R^2$ into $\RP^2$. For the rest of this paper we will work in $\RP^2$.

The constructions described in this paper are most naturally viewed as the radial projection of a configuration in $\R^3$ onto $\RP^2$. A point $p=(x,y,z)\in\R^3\setminus\{0\}$ projects to the point $[p]=[x:y:z]\in\RP^2$. For $q=(a,b,c)\in \R^3\setminus\{0\}$, define the line
\[\ell_q=\{[x:y:z]\in\RP^2:ax+by+cz=0\}.\]
We sometimes write $\tilde \ell_q=\{(x,y,z)\in\R^3:ax+by+cz=0\}$ for the plane in $\R^3$ which projects to $\ell_q$. In this paper, we will always use the term \emph{plane} to refer to a plane in $\R^3$ which contains the origin.

\begin{prop}[the symmetric construction]
\label{prop:symmetric-construction}
For $L\geq 1$, define
\[\cP=\{[p]:p\in[-L,L]^3\setminus\{(0,0,0)\}\}\]
and
\[\cL=\{\ell_q:q\in[-L,L]^3\setminus\{(0,0,0)\}\}.\]
Then $|\cP|=|\cL|=n=\Theta(L^3)$ and $I(\cP,\cL)=\Theta(L^4)=\Theta(n^{4/3})$.
\end{prop}

It is possible to prove this result by direct computation. Instead we present a more conceptual proof which will generalize more readily in \cref{sec:family-of-examples}. The main idea is to find many $L$-rich lines by finding many planes which intersect $[-L,L]^3$ in a $\sqrt L\times \sqrt L$ grid. The plane $\spn\{u,v\}$ will work if $su+tv\in[-L,L]^3$ for all $s,t\in[\sqrt L]$. Thus we should pick $u,v$ in the smaller grid $[-\sqrt{L},\sqrt{L}]^3$. In the following proof, we will carry out the details of this strategy and check that all the lines produced lie in $\cL$.

\begin{proof}
Clearly $(2L+1)^3\geq |\cP|=|\cL|$. To lower-bound this quantity, consider the number of triples of positive integers $(x,y,z)\in[L]^3$ with $\gcd(x,y,z)=1$. Removing the triples with $d\mid x,y,z$ for each $d\geq 2$, we can bound
\begin{align*}
|\cP|\geq L^3\paren{1-\sum_{d\geq 2}\frac 1{d^3}}=\Omega(L^3).
\end{align*}
Thus $|\cP|=|\cL|=\Theta(L^3)$.

Let $M=\lfloor\sqrt {L/2}\rfloor$. Consider $\cQ=\{[p]:p\in [-M,M]^3\setminus\{(0,0,0)\}\}$. As before, this set contains $\Theta(M^3)$ points, and each line contains at most $O(M^2)$ of them: its lift is a plane and each plane intersects $[-M,M]^3$ in at most $(2M+1)^2$ points. Since no more than half of $\cQ$ lies on any line, we can apply Beck's theorem \cite{Bec83}. Thus there are $\Omega(|\cQ|^2)=\Omega(M^6)=\Omega(L^3)$ lines through at least two points of $\cQ$ 

Consider one such line $\ell$ through distinct points $[u],[v]\in\cQ$. We claim that $\ell\in\cL$. To see this, note that the lift of $\ell$ is some plane $\tilde\ell_q$ spanned by the points $u,v\in[-M,M]^3$. Here $q$ is any vector perpendicular to $u,v$, so we can take $q=u\times v$. Since $u,v\in[-M,M]^3$, we have $u\times v\in[-2M^2,2M^2]^3\subseteq [-L,L]^3$. Thus we see that the line $\ell_q$ through $[u],[v]$ is a member of $\cL$.

Next we claim that each $\ell_q$ produced in this way passes through $\Omega(L)$ points of $\cP$. Recall that $\tilde\ell_q$ is spanned by the linearly independent vectors $u,v\in[-M,M]^3$. Let $N=\lfloor L/(2M)\rfloor$. For $s,t\in[N]$, the vector $su+tv$ lies in $[-L,L]^3$. Since $u,v$ are linearly independent, we have $[su+tv]\neq[s'u+t'v]$ as long as $[s:t]\neq[s':t']$. By a similar argument, we can lower-bound the number of pairs $(s,t)\in[N]^2$ with $\gcd(s,t)=1$ by
\[N^2\paren{1-\sum_{d\geq 2}\frac1{d^2}}=\Omega(N^2).\]
Thus there are $\Omega(N^2)=\Omega(L)$ points of $\cP$ on each of these lines. 

We have found $\Omega(L^3)$ lines, each lying in $\cL$ and each containing $\Omega(L)$ points of $\cP$. Thus $I(\cP,\cL)=\Omega(L^4)$; the matching upper bound follows from the Szemer\'edi--Trotter theorem.
\end{proof}

\section{The symmetric construction is not a Cartesian product}
\label{sec:not-cartesian-product}

In this section we show that the point set $\cP$ of the symmetric construction is not similar to a Cartesian product. In particular, no Cartesian product of size at most $n$ contains a positive fraction of $\cP$. Furthermore, this property is preserved under projective transformations.

A \emph{pencil} of $s$ lines in $\RP^2$ is a set of the form $\cL=\bigcup_{i=1}^s \ell_i$ where $\ell_1,\ldots,\ell_s$ are lines all passing through a common point, called the \emph{center} of $\cL$. The Cartesian product $S\times T$ can be viewed as the intersection of two pencils $\cL,\cL'$ where $\cL$ consists of the $s$ vertical lines $\{[x:y:z]:x=iz\}$ for $i\in S$ and $\cL'$ consists of the $t$ horizontal lines $\{[x:y:z]:y=jz\}$ for $j\in T$. Note that $\cL$ is a pencil with center $[0:1:0]$ and $\cL'$ is a pencil with center $[1:0:0]$. As the notion of a pencil is preserved under projective transformations, it suffices to bound $|\cP\cap(\cL\cap\cL')|$ where $\cL,\cL'$ are a pair of disjoint pencils. We say that $\cL,\cL'$ are \emph{disjoint} if their centers are distinct and neither pencil contains the line joining the centers. With this definition, if $\cL,\cL'$ are disjoint and have sizes $s,t$, then $|\cL\cap\cL'|=st$.

We can already show that $\cP$ is far from a Cartesian product by bounding the intersection of $\cP$ with a single pencil.

\begin{prop}
\label{prop:pencil-intersection}
Let $\cP\subset\RP^2$ be the set of $n$ points defined in \cref{prop:symmetric-construction}. For any pencil $\cL$ of $s$ lines,
\[\abs{\cP\cap\cL}=O(n^{2/3}s^{1/2}).\]
\end{prop}

One way to prove this result involves explicitly bounding the number of lattice points on a plane in terms of the height of its normal vector. Instead we choose to present a more conceptual proof using the ``consecutive-sector sumset argument'' from \cite{Sol09}.

\begin{proof}
Say the lines in $\cL$ lift to planes $\tilde\ell_1,\ldots,\tilde\ell_s$ in $\R^3$. These planes all share some line $\lambda$ through the origin where $[\lambda]$ is the center of $\cL$. Pick a generic plane $H$ containing $\lambda$; now $H$ divides $\R^3$ into two open half-spaces $H_+$ and $H_-$.

Remove the pencil center $[\lambda]$ from $\cP$ if necessary and write $r_1,\ldots ,r_s$ for the numbers of remaining points on the lines. Without loss of generality, suppose that $r_1\geq\cdots\geq r_s$. For each point of $\cP$, choose one lift of it in $[-L,L]^3$; we may choose its sign so that it lies in $H_+$. Let $\tilde\cP$ be the set of lifts.

For $j\ge2$, consider the half-planes $\tilde\ell_1\cap H_+,\ldots,\tilde\ell_j\cap H_+$ of the $j$ richest lines. Reorder these by the angle they make with $H$. Then the half-planes define $j-1$ disjoint sectors in $H_+$ (i.e., the $i$th sector is the open region in $H_+$ bounded by $\tilde\ell_i$ and $\tilde\ell_{i+1}$). For each $u\in \tilde\ell_i\cap \tilde\cP$ and $v\in\tilde\ell_{i+1}\cap\tilde\cP$, consider the sum $u+v$. This sum lies in the $i$th sector and is an element of the grid $[-2L,2L]^3$. Now if $u+v=u'+v'$, then $u-u'=v'-v$. The left-hand side lies in $\tilde\ell_i$ and the right-hand side lies in $\tilde\ell_{i+1}$, so this vector must actually lie in their intersection: the line $\lambda$. For any $u\in \tilde\ell_i\cap\tilde\cP$ there are thus at most $2L+1$ choices for $u'$ since any such $u'$ must lie on the line through $u$ parallel to $\lambda$. As any line contains at most $(2L+1)$ points of $[-L,L]^3$, this gives the desired bound.

As both $\tilde\ell_i,\tilde\ell_{i+1}$ contain at least $r_j$ points of $\tilde\cP$, we have found $r_j^2$ sums, all lying in $[-2L,2L]^3$ and all appearing with multiplicity at most $2L+1$. As these sums all lie in the $i$th sector; we can sum over the $j-1$ disjoint sectors to conclude that 
\[(2L+1)\abs{[-2L,2L]^3}\geq\sum_{i=1}^{j-1}\abs{\tilde\ell_i\cap \tilde\cP}\cdot\abs{\tilde\ell_{i+1}\cap \tilde\cP}\geq (j-1)r_j^2.\]
This rearranges to $r_j=O(L^2/\sqrt{j-1})$ for each $2\leq j\leq s$.

We have the easy bound $r_1\le(2L+1)^2$, since every plane contains at most that many points of $[-L,L]^3$. Summing the two bounds gives
\begin{align*}
\abs{\cP\cap\cL}
&\leq1+\sum_{j=1}^s r_j\\
&=O\paren{L^2+\sum_{j=2}^s \frac{L^2}{\sqrt{j-1}}}\\
&=O(L^2s^{1/2}).\qedhere
\end{align*}
\end{proof}

This result is tight for $s\leq n^{2/3}$, as can be seen by taking $\cL$ to consist of the $s$ richest vertical lines. (For $s\geq n^{2/3}$, the trivial bound $|\cP\cap\cL|\leq n$ is tight.) Specifically, consider the lines $\{x=a/d\}$ for $a,d\in[s^{1/2}]$ with $\gcd(a,d)=1$. Such a line contains on the order of $n^{2/3}/\max(a,d)$ points of $\cP$, which sums to $|\cP\cap\cL|=\Theta(n^{2/3}s^{1/2})$.

Suppose that $\cL,\cL'$ are pencils of size $s,t$ where $st\leq n$. Supposing $s\leq t$, we have $s\leq n^{1/2}$. Then \cref{prop:pencil-intersection} implies
\[|\cP\cap(\cL\cap\cL')|\leq |\cP\cap\cL|=O(n^{2/3}(n^{1/2})^{1/2})=O(n^{11/12}).\]
To improve this bound, we need to consider both pencils.

As a warm-up, consider the intersection of two axis-aligned pencils: $\cL$ consisting of $s$ vertical lines and $\cL'$ consisting of $t$ horizontal lines. The intersection of the vertical line $\{x=a/d\}$ and the horizontal line $\{y=b/e\}$, with both fractions written in lowest terms, is the point $[ae:bd:de]$. Setting $g=\gcd(d,e)$, this point can be written in lowest terms as $[ae/g:bd/g:de/g]$.

Suppose for now that every vertical line has denominator $d\in[D,2D)$ and every horizontal line has denominator $e\in[E,2E)$. Fix a vertical line $\ell=\{x=a/d\}$; we count the number of points on $\ell$, grouping by the value of $g$. For a horizontal line $\{y=b/e\}$ to have intersection in $\cP$ we must have $|bd/g|\leq n^{1/3}$. This implies that $|b/e|\leq n^{1/3}g/de\leq n^{1/3}g/DE$. Next we need to bound the number of potential fractions $b/e$ with magnitude at most $n^{1/3}g/DE$. Consider distinct rationals $b/e\neq b'/e'$ where $g=\gcd(d,e)=\gcd(d,e')$ and $e,e'\in[E,2E)$. These two must be separated since
\[\abs{\frac be-\frac{b'}{e'}}=\frac{\abs{be'-b'e}}{ee'}\geq \frac{g}{4E^2},\]
where the final inequality holds since $be'-b'e$ is a non-zero multiple of $g$. Dividing these two bounds, we see that there are at most $8n^{1/3}E/D$ points of $\cP\cap(\ell\cap\cL')$ with this value of $g$. Summing over all possible $g\mid d$, we pick up a factor of $\tau(d)$, the number of divisors of $d$. The elementary divisor bound gives $\tau(d)\leq d^{o(1)}$. In the regime $D\leq n^{O(1)}$, we thus see that each vertical line contains at most $n^{1/3+o(1)}E/D$ points of $\cP\cap\cL'$.

Summing this bound over the $s$ vertical lines gives a bound of $sn^{1/3+o(1)}E/D$. A symmetric argument on the horizontal lines instead gives the bound $tn^{1/3+o(1)}D/E$. Averaging these two gives the bound $|\cP\cap(\cL\cap \cL')|\leq n^{1/3+o(1)}\sqrt{st}$. We proved this bound under the hypothesis that all lines had denominators $d\in[D,2D)$ and $e\in[E,2E)$. However, every vertical or horizontal line intersecting $\cP$ has denominator at most $n^{1/3}$, so we can take a dyadic decomposition of $[n^{1/3}]^2$ into $\log^2 n$ blocks. Summing the contribution from each dyadic block gives the same $n^{1/3+o(1)}\sqrt{st}$ bound as the $n^{o(1)}$ absorbs the $\log^2 n$ term.

With a little more work, the same strategy allows us to prove the same $n^{1/3+o(1)}\sqrt{st}$ bound for the intersection of $\cP$ with any two pencils. This result also immediately implies a bound on the largest Cartesian product contained in $\cP$ and the smallest Cartesian product containing a constant fraction of $\cP$. All of these results are tight up to the $n^{o(1)}$ factor.

\begin{thm}
\label{thm:not-cartesian-product}
Let $\cP\subset\RP^2$ be the set of $n$ points defined in \cref{prop:symmetric-construction}. For disjoint pencils $\cL,\cL'$ of sizes $s,t$, we have the bound
\[|\cP\cap(\cL\cap\cL')|\leq n^{1/3+o(1)}\sqrt{st}.\]
In particular, if $st\leq n$, then $|\cP\cap(\cL\cap\cL')|\leq n^{5/6+o(1)}$. Furthermore, if $\cL\cap\cL'\subseteq\cP$, then $st\leq n^{2/3+o(1)}$ and if $|\cP\cap(\cL\cap\cL')|=\Theta(n)$, then $st\geq n^{4/3-o(1)}$.
\end{thm}

\begin{proof}
Let $\cL$ consist of the lines $\ell_1,\ldots\ell_s$ with center $q$ and let $\cL'$ consist of the lines $\ell'_1,\ldots,\ell'_t$ with center $q'$. By the disjointness assumption, $q\neq q'$.

We first prune the configuration slightly. Repeatedly remove any line containing at most one point of $\cP\cap(\cL\cap\cL')$. This decreases $|\cP\cap(\cL\cap\cL')|$ by at most $s+t$. Note that each line is at most $(2L+1)^2$-rich for $\cP$. This gives the trivial bound of $O(L^2\min\{s,t\})$ on the size of the intersection. Averaging this trivial bound with $s+t$ shows that we have removed $O(L\sqrt{st})$ intersections so far. Since each remaining line contains at least two points of $\cP\cap(\cL\cap\cL')$, we may assume that $s,t\geq 2$.

For a vector $p\in\Z^3\setminus\{(0,0,0)\}$, its \emph{content} is $\cont(p)=\gcd(p_1,p_2,p_3)$. A vector $p$ is \emph{primitive} if $\cont(p)=1$. We next pick primitive integer vectors which are the representatives of the points and lines under consideration.

For each line $\ell_i$, pick a primitive integer vector $x_i$ defining it. (In other words $\ell_i=\{[p]:p^\intercal x_i=0\}$.) For two points $[p],[p']\in\cP\cap\ell_i$, we can take $x_i$ proportional to the cross product $p\times p'$, so this implies that such an $x_i$ exists with coordinates bounded in magnitude by $O(L^2)$. Then write $q$, the center of the pencil, as $q=[u]$ for a primitive integer vector $u$. Again we can take $u$ proportional to $x_1\times x_2$, so such a $u$ exists with coordinates bounded by $O(L^4)$. Do the same for the other pencil, producing vectors $y_1,\ldots,y_t$ and $v$. As necessary, replace each $x_i$ with $-x_i$ so that $x_i\cdot v>0$ and similarly $y_j\cdot u>0$. (We never have $x_i\cdot v=0$ or $y_j\cdot u=0$ since the corresponding line would pass through both $q=[u]$ and $q'=[v]$.)

Define
\[d_i=x_i\cdot v>0\qquad\text{and}\qquad e_j=y_j\cdot u>0.\]
These are the analogues of the denominators we used in the warm-up. For a pair of lines $\ell_i,\ell'_j$, their intersection is $[p]$ where the primitive integer vector $p$ is defined by
\[p=\frac{x_i\times y_j}{g}\qquad\text{where}\qquad g=\cont(x_i\times y_j).\]
These parameters play the same role as $d,e,g$ in the warm-up. We no longer have $g=\gcd(d_i,e_j)$, but we will show that $g\mid d_i,e_j$ which is sufficient.

We can also reverse this process: given $[p]$ we can solve for $x_i,y_j$ so that $[p]$ is the intersection of $\ell_i,\ell'_j$. As $\ell_i$ is the line through $[u],[p]$, we know that $x_i$ is proportional to $u\times p$. To find out which multiple, we expand the vector triple product $u\times p=u\times(x_i\times y_j)/g$ which gives
\[u\times p=\frac{e_j}g x_i\qquad\text{and}\qquad v\times p=-\frac{d_i}g y_j.\]
As $x_i$ is primitive and $u\times p$ is an integer vector, we see that $g\mid e_j$. The symmetric argument gives the second equation above as well as $g\mid d_i$.

Restrict attention to a dyadic block $d_i\in[D,2D)$ and $e_j\in[E,2E)$. Note that by our bounds on the magnitudes of the coordinates of $x_i,y_j,u,v$, we can assume $D,E=O(L^6)$. For a fixed line $\ell_i$, we will count intersections grouped by the value of $g\mid d_i$. In the warm-up, we showed that the values $b/e$ were separated for intersections $p=(ae/g,bd/g,de/g)$. Considering $p/e$, the middle coordinate of this vector is $b/e$ multiplied by the (constant) factor $d/g$. In analogy to this, we will show that the vectors $p/e_j$ are separated in an appropriate sense.

Consider distinct $[p],[p']\in\ell_i$ where $[p]$ lies on $\ell'_j$ and $[p']$ lies on $\ell'_{j'}$. Assume the two intersections have the same value of $g$. As $p=x_i\times y_j/g$ and $p'=x_i\times y_{j'}/g$, we can expand using the triple product identity to get
\[e_{j'}p-e_jp'
=\frac{x_i\times(e_{j'}y_j-e_jy_{j'})}g
=\frac{x_i\times((y_{j'}\cdot u)y_j-(y_j\cdot u)y_{j'})}g
=\frac{x_i\times(u\times(y_j\times y_{j'}))}g.\]
Note that $y_j,y_{j'}$ are the normals of lines intersecting at $[v]$, so $y_j\times y_{j'}=\alpha v$ for some $\alpha\in\R$. Further expanding with the triple product identity thus gives
\[e_{j'}p-e_jp' = \frac{\alpha}g x_i\times (u\times v)=\frac{\alpha}g((v\cdot x_i)u-(u\cdot x_i)v)=\frac{\alpha d_i}g u.\]
To get large separation between these vectors, we want to show that $\alpha/g$ is an integer.

To see this, note that the equations $gp=x_i\times y_j$ and $gp'=x_i\times y_{j'}$ imply that both $y_j$ and $y_{j'}$ are parallel to $x_i$ modulo $g$. Thus they are parallel to each other modulo $g$ so their cross product is $\alpha v$ where $\alpha$ is an integer multiple of $g$. To make this argument rigorous, pick an integer vector $z$ so that $z\cdot x_i=1$. This is possible since $x_i$ is primitive. Then the triple product identity gives
\[z\times (x_i\times y_j)=(z\cdot y_j)x_i-y_j.\]
The left-hand side is equal to $z\times gp$ and thus has all coordinates divisible by $g$. Therefore we can write $y_j= a_j x_i+ gz_j$ for some integer $a_j=z\cdot y_j$ and integer vector $z_j$. Similarly $y_{j'}=a_{j'}x_i+gz_{j'}$. Expanding out $y_j\times y_{j'}$ in terms of these two formulas, we see that its coordinates are divisible by $g$. As $y_j\times y_{j'}=\alpha v$ with $v$ primitive, we see that $\alpha$ is an integer multiple of $g$, say $\alpha=gk$. Putting everything together, we have
\[\frac{p}{e_j}-\frac{p'}{e_{j'}}=\frac{kd_i}{e_je_{j'}} u.\]

Thus the vectors $p/e_j$ corresponding to an intersection $\ell_i\cap\ell'_j$ with the specified value of $g$ all lie on an affine line in direction $u$. These vectors lie in the box $[-L/E,L/E]^3$ and they are separated by at least $(D/4E^2)u$. This implies that the number of possible intersections is at most
\[1+\frac{8LE}{D\|u\|_\infty}.\]
We sum this quantity over all values of $g\mid d_i$ which picks up a factor of $\tau(d_i)\leq d_i^{o(1)}\leq L^{o(1)}$, giving a total bound of
\[L^{o(1)}\paren{1+\frac{LE}{D\|u\|_\infty}}\]
for this line $\ell_i$.

Summing over all $s$ lines $\ell_i$ bounds the total number of intersections in $\cP$. Averaging this bound with the symmetric bound gives
\[\sqrt{st}L^{o(1)}\paren{1+\frac{LE}{D\|u\|_\infty}}^{1/2}\paren{1+\frac{LD}{E\|v\|_\infty}}^{1/2}.\]
Using $\|u\|_\infty,\|v\|_\infty\geq 1$, the main term is of the appropriate size. Now we check that neither of the cross terms can be too large.

Suppose there is at least one intersection $[p]\in\cP$ of lines $\ell_i,\ell_j'$ with $d_i\in[D,2D)$ and $e_j\in[E,2E)$. Consider the equation $u\times p=(e_j/g)x_i$. As $g\mid d_i$, every coordinate on the right-hand side is a multiple of $e_j/g\geq e_j/d_i\geq E/2D$. However, every coordinate on the left-hand side is bounded by $2\|u\|_\infty\|p\|_\infty\leq 2L\|u\|_\infty$. Thus we conclude that if there is at least one intersection in this dyadic block, we have the inequality
\[2L\|u\|_\infty\geq \frac E{2D},\]
implying 
\[\frac{LE}{D\|u\|_\infty}\leq 4L^2.\]

Thus the quantity above can be bounded by
\[\sqrt{st}L^{o(1)}\paren{1+2L+2L+\frac{L}{\|u\|_\infty^{1/2}\|v\|_\infty^{1/2}}}\leq L^{1+o(1)}\sqrt{st}.\]

As $D,E\leq O(L^6)$, we can sum this bound over $O(\log^2L)$ dyadic blocks, proving the desired result.
\end{proof}

We show that the $|\cP\cap(\cL\cap\cL')|\leq n^{5/6+o(1)}$ bound is tight for pencils satisfying $st\leq n$. First we give an elementary construction showing that the $5/6$ in the exponent is tight, and then we show that the $n^{o(1)}$ factor is necessary as well.

\begin{example}
\label{ex:56}
Let $S=\{a/d:a\in[L],d\in[L^{1/2}],\gcd(a,d)=1\}$. Clearly $|S|\leq L^{3/2}=\Theta(n^{1/2})$. We will show that $|\cP\cap(S\times S)|=\Omega(L^{5/2})$. To see this, consider a vertical line $\{x=a/d\}$ and a horizontal line $\{y=b/d\}$ where the denominators of these two are equal. They intersect at the point $[a:b:d]\in\cP$. We thus get one intersection point for each triple $(a,b,d)\in[L]\times[L]\times[L^{1/2}]$ with $\gcd(a,d)=\gcd(b,d)=1$. One can easily compute that there are $\Omega(L^{5/2})$ of these points.
\end{example}

The issue with this construction is that two lines $\{x=a/d\}$ and $\{y=b/e\}$ typically do not intersect at a point of $\cP$ unless their denominators are equal. To improve this construction, we will choose a denominator set where each denominator shares many common factors with several other denominators.

We shrink the numerator set from $[L]$ to $[L/\log L]$ and replace the denominator set by some subset $D\subset[L]$ of size $L^{1/2}\log L$. With no constraint on $D$, this construction is a factor of $1/\log L$ worse than \cref{ex:56}. To improve it, we choose $D$ so that each element has very large GCD with $\omega(\log L)$ other elements, giving a gain of $\omega(1)$.

\begin{example}
\label{ex:breaking-56}
Let $p_1,\ldots,p_{2m}$ be primes in the interval $[\log L/2,\log L]$. By the prime number theorem, we can take $m=\Theta(\log L/\log\log L)$. Let $q_1,\ldots,q_r$ be primes in the interval $[L^{2/3}/2,L^{2/3}]$ for some $r$ to be specified later. Define
\[D=\set{q_j\prod_{i\in I}p_i:j\in[r], I\in\binom{[2m]}m},\]
i.e., the product of one $q_j$ with exactly $m$ of the $p_i$. Note that each element of $D$ is bounded by $L^{2/3}(\log L)^m\leq L/\log L$. Now define
\[S=\{a/d:a\in[L/\log L],d\in D,\gcd(a,d)=1\}.\]
Note that the fraction of numerators $a$ which are not coprime to a specific denominator $d=q_j\prod p_i$ is bounded by
\[\frac1{q_j}+\sum_{i\in I}\frac1{p_i}\leq \frac2{L^{2/3}}+\frac{2m}{\log L}=o(1).\]
We thus have $|S|= \Theta(\tfrac{L}{\log L}\binom{2m}m r)$. Pick $r=L^{1/2-o(1)}$ so that this quantity is $\Theta(L^{3/2})=\Theta(n^{1/2})$.

Consider two denominators $d,e$ that have the same $q_j$ and share $m-1$ of the primes $p_i$. Then we can write $d=p_ig$ and $e=p_{i'}g$ for some integer $g$ and distinct $i,i'\in[2m]$. Now the intersection of the vertical line $\{x=a/d\}$ and the horizontal line $\{y=b/e\}$ is $[ae/g:bd/g:de/g]=[ap_{i'}:bp_i:p_ie]$. As $p_i,p_{i'}\leq \log L$ and $a,b,e\leq L/\log L$, this point lies in $\cP$.

Take one of the $\Theta(L^{3/2})$ choices of $a/d\in S$; there are exactly $m^2$ choices for the second denominator $e$. Then there are $\Theta(L/\log L)$ choices for $b$ coprime to $e$, giving a total of $\Omega(L^{5/2} m^2/\log L)=\Omega(L^{5/2}\log L/(\log\log L)^2)=\Omega(n^{5/6}\log n/(\log\log n)^2)$ points of $\cP$ in $S\times S$.
\end{example}

The symmetric construction is symmetric under point-line duality. Thus \cref{thm:not-cartesian-product} shows in a strong sense that this construction does not resemble a Cartesian product, even after applying a projective transformation and/or point-line duality. This answers \cite[Problem 2]{DSS25} in the negative.

\section{A two-dimensional family of examples}
\label{sec:family-of-examples}

For parameters $X,Y,Z\geq 1$ with $XYZ=n$ consider
\[\cP=\{[p]:p\in([-X,X]\times[-Y,Y]\times[-Z,Z])\setminus\{(0,0,0)\}\}.\]
This is the projection of an $X\times Y\times Z$ box. The case of $X=Y=Z=n^{1/3}$ is the symmetric construction from \cref{sec:symmetric-construction}. For $X=Y=n^{1/2}$ and $Z=1$, this is the point set of Erd\H{o}s's construction \cite{Erd85} while taking $X=n^{2/3}$ and $Y=n^{1/3}$ and $Z=1$ gives Elekes's construction \cite{Ele02}.

To construct the corresponding sets of lines, define $A,B,C\geq 1$ so that $ABC=m$ and $XA=YB=ZC=m^{1/3}n^{1/3}$. Then consider
\[\cL=\{\ell_q:q\in([-A,A]\times[-B,B]\times[-C,C])\setminus\{(0,0,0)\}\}.\]
A point $[x:y:z]$ lies on $\ell_{(a,b,c)}$ if $ax+by+cz=0$. By our choice of parameters, the left-hand side is an integer of magnitude at most $3m^{1/3}n^{1/3}$. Heuristically, if this expression were uniformly distributed on $[-3m^{1/3}n^{1/3},3m^{1/3}n^{1/3}]$ one would expect $\Theta(mn/m^{1/3}n^{1/3})=\Theta(m^{2/3}n^{2/3})$ incidences. We will shortly show that this intuition is correct.

Before we get there, we first explain how to generalize this family from $\Q$ to other algebraic number fields. Following Currier \cite{Cur25b}, we make the following definition.

\begin{defn}
A set $\{\lambda_1,\ldots,\lambda_d\}\subset\R$ is a \emph{(real) $K$-nice basis} if $\lambda_1,\ldots,\lambda_d$ are $\Q$-linearly independent, if $d\leq K$, and if there exist integers $c_{ijk}$ with $|c_{ijk}|\leq K$ such that
\[\lambda_i\lambda_j=\sum_{k=1}^d c_{ijk}\lambda_k\]
for all $i,j$.
\end{defn}

\begin{rem}
It is not hard to see that if $\lambda_1,\ldots,\lambda_d$ is a real $K$-nice basis, then $\spn_\Q\{\lambda_1,\ldots,\lambda_d\}$ is an algebraic number field whose discriminant is $O_K(1)$ and which has a real embedding. Conversely, if $L$ is an algebraic number field with discriminant $\Delta$ and a real embedding, then there exists a real $O_{|\Delta|}(1)$-nice basis $\lambda_1,\ldots,\lambda_d$ so that $L=\spn_\Q\{\lambda_1,\ldots,\lambda_d\}$. There may, however, be many nice bases corresponding to the same number field.
\end{rem}

For a $K$-nice basis $\Lambda=\{\lambda_1,\ldots,\lambda_d\}$ and $X\geq 1$, define
\[G_X(\Lambda)=\set{\sum_{i=1}^d c_i\lambda_i: c_i\in\Z,\, |c_i|\leq X^{1/d}}.\]
This is a $d$-dimensional generalized arithmetic progression of size exactly $(2\floor{X^{1/d}}+1)^d=\Theta_d(X)$.

The sets $G_X(\Lambda)$ behave like an interval in two important ways. For any $K$-nice basis $\Lambda$ and $X,Y\geq 1$ it follows immediately from the definition that 
\begin{equation}
\label{eq:gap-properties}
G_X(\Lambda)\pm G_Y(\Lambda)\subseteq G_{2^K\max\{X,Y\}}\qquad\text{and}\qquad G_X(\Lambda)G_Y(\Lambda)\subseteq G_{K^{3K}XY}.
\end{equation}

Because of these properties, the previous constructions easily generalize, where we replace every interval $[-X,X]$ with the corresponding generalized arithmetic progression $G_X(\Lambda)$.

\begin{prop}
\label{prop:tight-examples}
Let $\Lambda$ be a (real) $K$-nice basis. For any $n,m\geq 1$ satisfying $m^{1/2}\ll_K n\ll_K m^2$ and any $X,Y,Z,A,B,C\geq 1$ satisfying $XYZ=n$ and $ABC=m$ and $XA=YB=ZC=m^{1/3}n^{1/3}$, the following holds. Set
\[\cP=\set{[p]:p\in (G_X(\Lambda)\times G_Y(\Lambda)\times G_Z(\Lambda))\setminus\{(0,0,0)\}} \]
and
\[\cL=\set{\ell_q:q\in (G_A(\Lambda)\times G_B(\Lambda)\times G_C(\Lambda))\setminus\{(0,0,0)\}}.\]
Then $\cP$ is a set of $\Theta_K(n)$ points and $\cL$ is a set of $\Theta_K(m)$ lines such that $I(\cP,\cL)=\Theta_K(n^{2/3}m^{2/3})$.
\end{prop}

To give some intuition for the proof, consider the case $\Lambda=\{1\}$. Then $\cP$ is the projection of the box $\tilde\cP=[-X,X]\times[-Y,Y]\times[-Z,Z]$. Without loss of generality, suppose that $X\geq Y\geq Z$. Set $r=\Theta(n^{2/3}/m^{1/3})$. Our goal is to find $\Theta(m)$ lines which are $r$-rich for $\cP$ and show that they lie in $\cL$. Consider the plane $\tilde \ell_q$ in $\R^3$ corresponding to a line $\ell_q$ in $\RP^2$. For the plane to be $r$-rich it needs to intersect $\tilde\cP$ in a grid of size at least $r$. One way this could happen is if $\tilde\ell_q\cap\tilde\cP$ contains an $r^{1/2}\times r^{1/2}$ grid. This is possible if $Z\geq r^{1/2}$; on the other hand, if $Z\ll r^{1/2}$, then no plane can intersect $\tilde \cP$ in an $r^{1/2}\times r^{1/2}$ grid unless it lies in the $z=0$ plane, which is atypical.

As a consequence, the proof divides into two cases. In the \emph{thick} case, $Z\geq r^{1/2}$, we find many planes which intersect $\tilde\cP$ in an $r^{1/2}\times r^{1/2}$ grid. A typical plane of this type has its shortest vectors lying in the smaller box $[-X/r^{1/2},X/r^{1/2}]\times[-Y/r^{1/2},Y/r^{1/2}]\times[-Z/r^{1/2},Z/r^{1/2}]$. Thus in the thick case, we find many $r$-rich planes by considering those spanned by two vectors in this smaller box.

In the \emph{thin} case, $Z< r^{1/2}$, we instead find many planes which intersect $\tilde\cP$ in a $Z\times r/Z$ grid. A typical plane of this type intersects each horizontal slice $[-X,X]\times[-Y,Y]\times\{z\}$ in an $r/Z$-rich line. Two consecutive points along such a line typically differ by an element of $[-XZ/r,XZ/r]\times[-YZ/r,YZ/r]\times\{0\}$ while near the origin, say at $z=1$, the line typically contains a point from the smaller box $[-X/Z,X/Z]\times[-Y/Z,Y/Z]\times\{1\}$. Thus in the thin case, we aim to find many $r$-rich planes of the form $\spn\{ u, v\}$ with $ u\in[-X/Z,X/Z]\times[-Y/Z,Y/Z]\times\{1\}$ and $ v\in [-XZ/r,XZ/r]\times[-YZ/r,YZ/r]\times\{0\}$.

The general proof follows these same ideas, but we replace each interval with the generalized arithmetic progression $G(\Lambda)$ of the appropriate size. The strategy for the thick case is a direct generalization of the proof in \cref{sec:symmetric-construction}. The strategy for the thin case (especially for $Z=1$) is fairly analogous to the argument of Currier \cite[Theorem 1.3]{Cur25b}. 

For a set $S\subset\R^3$, we use the notation $[S]=\{[x:y:z]:(x,y,z)\in S\setminus\{0\}\}\subset\RP^2$. Similarly for $S\subset\R^2$, we use $[S]=\{[x:y]:(x,y)\in S\setminus\{0\}\}\subset\RP^1$. In the proof, it will be convenient to know that the set $\cP$ and several auxiliary sets have the expected size.

\begin{lemma}
\label{lem:projection-size}
Let $\Lambda$ be a $K$-nice basis. For any $X,Y,Z\geq 1$, we have
\[\abs{\sqb{G_X(\Lambda)\times G_Y(\Lambda)\times G_Z(\Lambda)}}=\Theta_K(XYZ)\]
and
\[\abs{\sqb{G_X(\Lambda)\times G_Y(\Lambda)}}=\Theta_K(XY).\]
\end{lemma}

\begin{proof}
First suppose that $X,Y,Z\geq 2^K$. Write $S=G_{2^{-K}X}(\Lambda)\times G_{2^{-K}Y}(\Lambda)\times G_{2^{-K}Z}(\Lambda)$ or $S=G_{2^{-K}X}(\Lambda)\times G_{2^{-K}Y}(\Lambda)$. Since $X,Y,Z\geq 2^K$, we know that each factor has size strictly greater than 1. As a consequence, no line contains more than half of $S$. Thus by Beck's theorem, we see that there are $\Theta(|S|^2)$ lines which are 2-rich for $S$. Group these lines by direction -- each collection of parallel lines has size at most $|S|$. Thus the lines must point in $\Omega(|S|)$ different directions. Now for $u,v\in S$, the line spanned by these points has direction $[u-v]$. By \cref{eq:gap-properties}, this direction lies in $\sqb{G_X(\Lambda)\times G_Y(\Lambda)\times G_Z(\Lambda)}$ or $\sqb{G_X(\Lambda)\times G_Y(\Lambda)}$, completing the proof.

The remaining case is easier. Supposing $X<2^K$, fix $x\in G_X(\Lambda)\setminus\{0\}$. Then
\[\abs{\sqb{G_X(\Lambda)\times G_Y(\Lambda)\times G_Z(\Lambda)}}\geq \abs{\sqb{\{x\}\times G_Y(\Lambda)\times G_Z(\Lambda)}}=\abs{ G_Y(\Lambda)\times G_Z(\Lambda)}=\Theta_K(YZ)=\Theta_K(XYZ).\]
The same proof works in the 2-dimensional case.
\end{proof}

\begin{proof}[Proof of \cref{prop:tight-examples}]
Set $r=C_Kn^{2/3}/m^{1/3}$ for some large constant $C_K$ to be chosen later. Without loss of generality, suppose that $X\geq Y\geq Z$. Define $\tilde \cP=G_X(\Lambda)\times G_Y(\Lambda)\times G_Z(\Lambda)$. 

\smallskip
\noindent\textbf{Thick case:} $Z\geq r^{1/2}$. 

Set $\tilde \cQ = G_{X/r^{1/2}}(\Lambda)\times G_{Y/r^{1/2}}(\Lambda)\times G_{Z/r^{1/2}}(\Lambda)$. As $Z/r^{1/2}\geq 1$, we have $|\tilde \cQ|=\Theta_K(n/r^{3/2})$.

Write $\cQ=[\tilde \cQ]\subset\RP^2$. By \cref{lem:projection-size}, we have $|\cQ|=\Theta_K(|\tilde \cQ|)=\Theta_K(n/r^{3/2})$. By Beck's theorem, there are $\Theta(|\cQ|^2)=\Theta_K(n^2/r^3)$ lines passing through at least two points of $\cQ$. This means that there are $\Theta_K(n^2/r^3)$ planes spanned by two points of $\tilde \cQ$. Write $\tilde\cL$ for this set of planes.

We first claim that each plane in $\tilde\cL$ has a normal vector in $G_A(\Lambda)\times G_B(\Lambda)\times G_C(\Lambda)$. Consider linearly independent $u,v\in \tilde \cQ$. Then $u,v$ span the plane $\tilde \ell_{u\times v}$. Computing this out, the first coordinate of $u\times v$ lies in $G_{Y/r^{1/2}}(\Lambda)G_{Z/r^{1/2}}(\Lambda)+G_{Y/r^{1/2}}(\Lambda)G_{Z/r^{1/2}}(\Lambda)\subseteq G_{C_KYZ/r}(\Lambda)$. The inclusion follows by \cref{eq:gap-properties} for any $C_K\geq (2K^3)^K$. Note that $C_KYZ/r=C_Kn/rX=n^{1/3}m^{1/3}/X=A$. Thus $(u\times v)_1\in G_A(\Lambda)$ and a similar computation shows that $u\times v\in G_A(\Lambda)\times G_B(\Lambda)\times G_C(\Lambda)$. Therefore all of the planes in $\tilde\cL$ project to lines in $\cL$.

We next study the richness of each $\tilde \ell_q\in\tilde\cL$. Suppose that $\tilde\ell_q$ is spanned by $u,v\in\tilde \cQ$. Consider the quantity $su+tv$ for $s,t\in G_{r^{1/2}/C_K}(\Lambda)$. By \cref{eq:gap-properties}, we have $su+tv\in \tilde \cP$. Thus each $\tilde\ell_q\in\tilde\cL$ is $|G_{r^{1/2}/C_K}(\Lambda)|^2=\Theta_K(r)$-rich for $\tilde \cP$. To complete this case, we need to check that the projection $\ell_q$ is still $\Omega_K(r)$-rich for $\cP$. However, since $u,v$ are linearly independent, we have $[su+tv]=[s'u+t'v]$ if and only if $[s:t]=[s':t']$. Thus each $\ell_q$ with $\tilde\ell_q\in\tilde\cL$ is $r'$-rich for $\cP$ where $r'=\abs{\sqb{G_{r^{1/2}/C_K}(\Lambda)^2}}$. By \cref{lem:projection-size}, we have $r'=\Theta_K(r)$, proving the desired result. (Note that the $n^2\gg_K m$ assumption implies that $r\gg_K 1$. Thus we can assume $r^{1/2}/C_K\geq 1$ and \cref{lem:projection-size} applies.)

\smallskip
\noindent\textbf{Thin case:} $Z< r^{1/2}$. 

Set $\tilde \cQ = G_{X/C_KZ}(\Lambda)\times G_{Y/C_KZ}(\Lambda)\times \{1\}$ and $\tilde \cR = G_{B}(\Lambda)\times G_{A}(\Lambda)\times \{0\}$. Note that we may have $Y/C_KZ<1$, in which case we take $G_{Y/C_KZ}(\Lambda)=\{0\}$. Since $Y\geq Z$, we still always have $|G_{Y/C_KZ}(\Lambda)|=\Theta_K(Y/Z)$. Let $\tilde\cL$ be the set of planes $\tilde\ell_{u\times v}$ spanned by $u,v$ for $u\in\tilde \cQ$ and $v\in \tilde \cR$.

We first claim that each plane in $\tilde\cL$ has normal in $G_A(\Lambda)\times G_B(\Lambda)\times G_C(\Lambda)$. This again follows by expanding out the cross product $u\times v$. Clearly the first coordinate lies in $G_A(\Lambda)$ and the second coordinate lies in $-G_B(\Lambda)=G_B(\Lambda)$. The third coordinate lies in $G_{X/C_KZ}(\Lambda)G_A(\Lambda)-G_{Y/C_KZ}(\Lambda)G_B(\Lambda)$. This set lies in $G_C(\Lambda)$ by \cref{eq:gap-properties} as $XA/Z=YB/Z=C$.

Next we study the richness of each $\tilde\ell_q\in\tilde\cL$. Say that $\tilde\ell_q$ is spanned by $u\in \tilde \cQ$ and $v\in\tilde \cR$. For $s\in G_{Z}(\Lambda)$ and $t\in G_{r/C_K^2Z}(\Lambda)$, we claim that $su+tv\in \tilde \cP$. This follows from \cref{eq:gap-properties} and the identities $Br/C_KZ=X$ and $Ar/C_KZ=Y$. As in the thick case, we see that the corresponding line $\ell_q$ is $r'$-rich for $\cP$ where $r'=\abs{\sqb{G_{Z}(\Lambda)\times G_{r/C_K^2Z}(\Lambda)}}$. By \cref{lem:projection-size}, we have $r'=\Theta_K(r)$. (Note that $r/C_K^2Z\geq r^{1/2}/C_K^2\geq 1$ since, as before, we have $r\gg_K 1$.)

So far we have shown that each $\tilde\ell_q\in\tilde\cL$ corresponds to a line $\ell_q\in\cL$ which is $\Theta_K(r)$-rich for $\cP$. To complete the proof, it remains to show that we have constructed enough lines, i.e., that $|\tilde\cL|=\Omega_K(m)$.

Write $\cL'=\{\ell_q:\tilde\ell_q\in\tilde\cL\}\subseteq\cL$. Set $\cQ=[\tilde \cQ]\subset\RP^2$ and $\cR=[\tilde \cR]\subset\RP^1$. By definition, $\cL'$ is the set of lines through an element of $\cQ$ pointing in a direction from $\cR$. We have
\[|\cQ|=|G_{X/C_KZ}(\Lambda)||G_{Y/C_KZ}(\Lambda)|=\Theta_K\paren{\frac{XY}{Z^2}}=\Theta_K\paren{\frac{n}{Z^3}}\]
and by \cref{lem:projection-size},
\[|\cR|=\Theta_K(AB)=\Theta_K\paren{\frac mC}=\Theta_K\paren{\frac{m^{2/3}Z}{n^{1/3}}}.\]
Note that $I(\cQ,\cL')=|\cQ||\cR|$ since there is a line through each point in each direction given by $\cR$. Now the Szemer\'edi--Trotter theorem implies that
\[|\cQ||\cR|=I(\cQ,\cL')=O\paren{|\cQ|^{2/3}|\cL'|^{2/3}+|\cQ|+|\cL'|}.\]

First note that $|\cR|=\Theta_K(m^{2/3}Z/n^{1/3})=\Omega_K(m^{2/3}/n^{1/3})$. Since $m\gg_K n^{1/2}$, we see that $|\cR|\gg 1$, so the $|\cQ|$ term on the right-hand side cannot dominate. Thus we conclude that
\[|\cL'|=\Omega\paren{\min\set{|\cQ|^{1/2}|\cR|^{3/2},|\cQ||\cR|}}=\Omega_K\paren{\min\set{m,\frac{m^{2/3}n^{2/3}}{Z^2}}}.\]
As we are in the thin case, $m^{2/3}n^{2/3}/Z^2>m^{2/3}n^{2/3}/r=m/C_K$. Thus we have found $|\cL'|=\Omega_K(m)$ lines in $\cL$, all of which are $\Omega_K(r)$-rich for $\cP$.
\end{proof}

\section{The structural Szemer\'edi--Trotter problem}
\label{sec:structure}

Given a tight example $(\cP,\cL)$ for the Szemer\'edi--Trotter theorem, one can produce another tight example via any of the following transformations.
\begin{itemize}
    \item apply a projective transformation $\Phi\colon \RP^2\to\RP^2$;
    \item apply point-line duality to swap $\cP,\cL$;
    \item pass to subsets $\cP'\subseteq\cP$ and $\cL'\subseteq\cL$ in such a way that preserves a constant fraction of the incidences;
    \item embed $\cP\subseteq\cP'$ and $\cL\subseteq\cL'$ for arbitrary supersets $\cP'$ and $\cL'$ that are only a constant factor larger.
\end{itemize}

Consider the examples which can be produced by applying these transformations to the family of examples defined in \cref{sec:family-of-examples}. First note that point-line duality simply exchanges $(X,Y,Z)$ and $(A,B,C)$, giving another example in the family.

Applying a projective transformation is also particularly simple to describe in this setting. For any projective transformation $\Phi\colon \RP^2\to\RP^2$, there exists an invertible $3\times 3$ matrix $M$ so that $\Phi([x])=[Mx]$. As $\ell_q=\{[x]:x^\intercal q=0\}$, we see that $\Phi(\ell_q)=\{[Mx]:x^\intercal q=0\}=\{[y]:(M^{-1}y)^\intercal q=0\}=\ell_{(M^{-1})^\intercal q}$.

From this discussion and the examples presented in the paper, it is natural to make the following conjecture.

\begin{conj}
\label{conj:structure}
For all $\epsilon>0$, there exists $K\geq 1$ with the following property. Let $\cP$ be a set of $n$ points and $\cL$ be a set of $m$ lines in $\R^2$, where $Km^{1/2}<n<m^2/K$ and $I(\cP,\cL)>\epsilon m^{2/3}n^{2/3}$. There exist a real $K$-nice basis $\Lambda$, parameters $X,Y,Z,A,B,C\geq 1$ which satisfy $XYZ=n$ and $ABC=m$ and $XA=YB=ZC=m^{1/3}n^{1/3}$, and a matrix $M\in\GL_3(\R)$ such that the following holds. Let $\cP'\subseteq\cP$ be the set of points of the form $[Mp]$ for $p\in G_X(\Lambda)\times G_Y(\Lambda)\times G_Z(\Lambda)$ and let $\cL'\subseteq\cL$ be the set of lines of the form $\ell_{(M^{-1})^\intercal q}$ for $q\in G_A(\Lambda)\times G_B(\Lambda)\times G_C(\Lambda)$. Then $|\cP'|\geq n/K$ and $|\cL'|\geq m/K$ and $I(\cP',\cL')\geq m^{2/3}n^{2/3}/K$.
\end{conj}

As mentioned in the introduction, this conjecture was very recently proved. The AI-generated proof, which has not been checked for correctness or edited for readability, is available at \cite{Hex}.

\end{document}